\documentclass[11pt,a4paper]{article}
\usepackage[margin=25mm]{geometry}
\usepackage[T1]{fontenc}
\usepackage[utf8]{inputenc}
\usepackage{lmodern,amsmath,amssymb,amsthm,microtype,booktabs}
\usepackage{needspace}
\usepackage[hidelinks]{hyperref}
\hypersetup{pdftitle={Sharper bounds for the limiting value of Robbins' problem},
  pdfauthor={Jose Maria Grau Ribas, Raul Sanchez Galan}}
\newtheorem{theorem}{Theorem}
\newtheorem{lemma}[theorem]{Lemma}
\newtheorem{proposition}[theorem]{Proposition}
\newcommand{\E}{\mathbb E}
\newcommand{\dd}{\,\mathrm d}
\newcommand{\ind}{\mathbf 1}
\newcommand{\e}{\mathrm e}
\newcommand{\calA}{\mathcal A}
\newcommand{\calR}{\mathcal R}

\newcommand{\doi}[1]{\href{https://doi.org/#1}{doi:\nolinkurl{#1}}}
\newcommand{\arxiv}[1]{\href{https://arxiv.org/abs/#1}{arXiv:#1}}
\makeatletter\@secpenalty=0\makeatother

\title{Sharper bounds for the limiting value\\ of Robbins' problem}
\author{\begin{tabular}[t]{c}
  Jos\'e Mar\'ia Grau Ribas\\[2pt]
  \small Departamento de Matem\'aticas\\[-1pt]
  \small Universidad de Oviedo\\[-1pt]
  \small Avda.\ Calvo Sotelo s/n, 33007 Oviedo, Spain\\[-1pt]
  \small \texttt{grau@uniovi.es}
  \end{tabular}\and
  \begin{tabular}[t]{c}
  Ra\'ul S\'anchez Gal\'an\\[2pt]
  \small 4i Intelligent Insights\\[-1pt]
  \small Tecnoincubadora Marie Curie\\[-1pt]
  \small PCT Cartuja, 41092 Sevilla, Spain\\[-1pt]
  \small \texttt{r.sanchez@4i.ai}
  \end{tabular}}
\date{}

\begin{document}
\maketitle

\begin{abstract}
Robbins' problem asks for the smallest expected rank that can be achieved when one of $n$ independent uniform random variables has to be
selected at the moment it is observed. The limit of this value as $n$ grows is not known. We show that it lies between 2.303 and 2.3083. The proof
is computer assisted. It uses no random numbers, and all rounding errors are taken into account. The lower bound follows from an exact identity that compares a given
rule with the optimal one, and the upper bound is the expected rank of an explicit rule with finite memory. In addition we simulate a rule that is
almost optimal. This locates the limit near $2.30651$, with a confidence interval of length two millionths whose coverage is proved.
\end{abstract}


\section{Introduction}

\subsection{The problem}
Let $X_1,\dots,X_n$ be independent and uniformly distributed on $[0,1]$. The values are shown one at a
time. Exactly one of them has to be selected, at the moment it is shown, and the choice is final. The aim
is to minimize the expected rank of the selected value among all $n$ values, where rank one belongs to the
smallest. The distribution of the values is known, and any continuous distribution can be transformed into the
uniform one. The minimal expected rank is
\[
   v_n=\inf_\tau\,\E\Bigl[\,\sum_{j=1}^n\ind_{\{X_j\le X_\tau\}}\Bigr],
\]
where $\tau$ runs through the stopping times of the sequence with values in $\{1,\dots,n\}$. The sequence
$(v_n)$ is nondecreasing and bounded \cite{AS,BF93}, so the limit
\[
   V=\lim_{n\to\infty}v_n
\]
exists. Herbert Robbins presented the problem at a conference in Amherst in June 1990, and it is known
under his name \cite{B05,BF93}. If only the relative ranks of the values can be observed, the corresponding limit is known
explicitly \cite{CMRS}. It is
\[
  \prod_{j=1}^\infty\Bigl(\frac{j+2}{j}\Bigr)^{1/(j+1)}=3.8695\ldots
\]

Neither $V$ nor the optimal rule is known. The difficulty is that the past never becomes irrelevant. A
selected value is compared with all values, including the rejected ones, and the optimal rule depends on
the complete history of observations \cite{BF96}. Gnedin \cite{G07} showed that this remains true in the
limit $n\to\infty$.

\subsection{State of the art}
\emph{Finite $n$.} Exact values are known for $n\le4$ only, among them $v_2=\frac54$, $v_3=1.3915\ldots$
\cite{BF93} and $v_4=1.4932\ldots$ \cite{DS}. Approximations for $n$ up to $100$ are computed in
\cite{BBMR}. A recursion that characterizes the optimal rule for every $n$ is given in \cite{GM}.

\emph{Upper bounds} are expected ranks of explicit rules. A memoryless rule selects $X_k$ if it lies below a
threshold that depends only on $k$ and $n$. The thresholds $2/(n-k+2)$ give $V\le\frac73$ \cite{BF93}, and Assaf and
Samuel-Cahn \cite{AS} reached $2.3267$. The best memoryless rules have the limiting value $2.32659\ldots$
\cite{BF93,GC}. Meier and S\"ogner \cite{MS} combined thresholds with relative ranks and obtained $2.32614$.
Gnedin and Carreira \cite{GC} used the rejected values in a sliding window. Their bound $2.313633$ was certified by
a computation of Prellberg, see \cite{GC}.

\emph{Lower bounds} concern all rules and are harder to obtain. Assaf and Samuel-Cahn \cite{AS} proved
$V>1.8502$ by a first-arrival decomposition. Bruss and Ferguson \cite{BF93} truncated the loss and estimated
the lower bound $1.908$ numerically. Whether $V$ exceeds $2$ was still listed as an open question in the survey
\cite{B05}. It was settled only in 2026, by the bound $V>2.0038$ with a formal proof in Lean \cite{mt} and
by the bound $V>2.2202$ of Gnedin and Carreira \cite{GC}, who compare with a reference rule. A refinement of this comparison gives about $2.27$
in ordinary floating-point arithmetic \cite{GC}.

\emph{Simulation} gives much more precise information, but only with a confidence statement. Mazzella
\cite{Ma}, Meng \cite{Me} and Gnedin and Carreira \cite{GC} simulated good rules, and the first two authors also
used dual martingales. The shortest of these intervals, due to Meng, has the length $7\cdot10^{-4}$.
Two further recent preprints treat the case $n=5$ \cite{Hu}, and the behaviour of the optimal threshold near the
end together with policy improvement in the Poisson model \cite{He}. Table~\ref{tab:hist} collects the bounds.

\begin{table}[tb]
\centering\small
\begin{tabular}{@{}lllll@{}}
\toprule
Source & & Lower & Upper & Method\\
\midrule
\multicolumn{5}{@{}l}{\emph{Proved or certified}}\\[1pt]
Bruss, Ferguson \cite{BF93} & 1993 & & $7/3$ & memoryless rule\\
Assaf, Samuel-Cahn \cite{AS} & 1996 & 1.8502 & 2.3267 & first arrivals; memoryless rule\\
Meier, S\"ogner \cite{MS} & 2017 & & 2.32614 & threshold and relative rank\\
mt0-svg \cite{mt} & 2026 & 2.0038 & & limited memory, formal proof\\
Gnedin, Carreira \cite{GC} & 2026 & 2.2202 & 2.313633 & reference rule; sliding window\\
Theorem~\ref{thm:main} & & \textbf{2.303} & \textbf{2.3083} & comparison identity; finite memory\\
\midrule
\multicolumn{5}{@{}l}{\emph{Numerical or statistical}}\\[1pt]
Bruss, Ferguson \cite{BF93} & 1993 & 1.908 & & truncated loss, extrapolation\\
Mazzella \cite{Ma} & 2026 & 2.2731 & 2.3088 & simulation, 99.9\% for each bound\\
Gnedin, Carreira \cite{GC} & 2026 & 2.27 & 2.3065 & comparison, not certified; simulated rule\\
Meng \cite{Me} & 2026 & 2.305939 & 2.306646 & simulation, coverage 99.98\%\\
Section~\ref{sec:num} & & 2.30650823 & 2.30651024 & simulation, coverage 99.9\%\\
Section~\ref{sec:num} & & 2.30650907 & 2.30650923 & simulation, 95\%, central limit\\
\bottomrule
\end{tabular}
\caption{Bounds for $V$. Coverage levels are nominal.}
\label{tab:hist}
\end{table}

\subsection{Results}
\begin{theorem}[computer assisted]\label{thm:main}
The limiting value satisfies \mbox{$2.303<V<2.3083$}.
\end{theorem}

Hence $v_n<2.3083$ for every $n$, and $v_n>2.303$ for all sufficiently large $n$. The best certified bounds known to us were $2.2202$ and $2.313633$.
The length of the certified interval decreases from $0.0934$ to $0.0053$.

The proof uses a Poisson model in which the problem is stationary in time. Its main tool is an exact
identity for the difference between the expected rank of a given rule and $V$
(Proposition~\ref{prop:id}). The unknown optimal cost enters this identity only where the given rule
decides wrongly, and there it can be replaced by simple estimates. With a rule that uses two deterministic thresholds this gives the lower bound
in Section~\ref{sec:low}. Comparison with a fixed rule is also the idea behind the lower bound in \cite{GC}. The
upper bound in Section~\ref{sec:up} is the cost of an explicit rule that
remembers essentially only how many rejected points lie in each of finitely many cells.

Both bounds are finite sums. The inequalities that lead to them are proved in Appendices~\ref{app:low} and~\ref{app:up}. The sums are evaluated with directed rounding: every operation is rounded in the direction
that is safe, and constants and elementary functions are enclosed in intervals. The computed bounds 2.303184 and 2.308260 are therefore rigorous, provided that the processor, the
compiler and our programs work correctly.

Section~\ref{sec:num} contains statistical results. We simulate a rule that is almost optimal and compare it with the optimal
rule. Theorem~\ref{thm:stat} encloses $V$ between two expectations of bounded random variables, whose difference is about
$6.5\cdot10^{-7}$. From this we obtain the interval $[2.30650823,\,2.30651024]$ with coverage $99.9\%$. A more accurate estimate of the loss gives
\begin{equation}\label{value}
   V=2.30650915\pm0.00000004 \qquad\text{(one standard error).}
\end{equation}
In contrast to Theorem~\ref{thm:main} these results depend on random numbers.

A supplement contains the error estimates for the lower bound (Section~S1), the proof of Theorem~\ref{thm:stat} (Section~S2), the computation of \eqref{value} (Section~S3) and a list of checks (Section~S4). It is an ancillary file of this arXiv submission.

\section{A stationary Poisson model}\label{sec:model}

\subsection{The model}
As $n\to\infty$ the problem turns into a stopping problem for a planar Poisson process
\cite{G07,GC}; a related model is studied in \cite{BS}. We use logarithmic time. Points $(t,x)$ arrive according to a Poisson
process of unit intensity on $(0,\infty)^2$, where $t$ is the time and $x$ the height at arrival. Afterwards a point sinks. At
time $t+u$ it has the height $x\e^{-u}$. For finite $n$ this corresponds to $t=-\log(1-\frac kn)$ and
$x=(n-k)X_k$. One point has to be selected at its arrival, and all others are rejected.

The history $h$ is the set of current heights of the rejected points. Write $h(x)$ for the number of
its elements below $x$. If a point of height $x$ is selected when the history is $h$, its
expected final rank is
\begin{equation}\label{stop}
   1+x+h(x),
\end{equation}
because the number of later points that arrive below the selected one has mean $\int_0^\infty x\e^{-u}\dd u=x$. Let
$W(h)$ be the minimal expected rank when the history is $h$. The values $v_n$ converge to the value of the Poisson
problem \cite{G07,GC}, so that
\[
   V=W(\varnothing).
\]
The \emph{reference rule} selects the first point of height at most $2$. It selects at the rate $2$, and the selected height is uniform on $[0,2]$.
Therefore a rejected point of current height $z$ ends up below the point selected by this rule with probability
\[
   S(z)=1-\tfrac z3\ \ (z\le2),\qquad S(z)=\tfrac{4}{3z^2}\ \ (z>2),
\]
and the expected rank attained by this rule from the history $h$ on is $F(h)=\frac73+\sum_{z\in h}S(z)$.

\subsection{Two estimates of the optimal cost}
If a point of height $x$ is selected after a further time $u$, we call $x\e^u$ its height in current
units, and denote it by $X^*$. An old point $z\in h$ ends up below the selected one if and only if $z<X^*$. We say that a rule $r$ \emph{ignores} $h$ if its decisions
depend only on the points that arrive later. Let $A_r$ be the expected rank of such a rule from the empty history, and let $B_r(z)$ be the probability that $X^*>z$. The simplest example is an
\emph{open-loop rule}, which selects the first point below a threshold that is a fixed function of time. All rules used here end with the reference rule.

\needspace{7\baselineskip}
\begin{lemma}\label{lem:LU}
Let $h$ be a history with $F(h)<\infty$.
\begin{enumerate}\itemsep1pt
\item[\textup{(a)}] $W(h)\ge V+w(h)$, where $w(h)=\inf\E\,h(X^*)$ and the infimum is taken over all rules. We have $w(h)=\omega(1)$
for the solution of
\begin{equation}\label{ode}
   \omega'(s)=-\int_0^\infty(\omega(s)-h(z))_+\dd z,\qquad \omega(0+)=h(\infty) ,
\end{equation}
where $h(\infty)\le\infty$ is the number of points of $h$.
\item[\textup{(b)}] $W(h)\le U^r(h)=A_r+\sum_{z\in h}B_r(z)$ for every rule $r$ that ignores $h$.
\end{enumerate}
\end{lemma}
\begin{proof}
The expected rank of the selected point among the new points is at least $V$ for every rule. The old points
add $h(X^*)$. This proves the inequality in (a). For $w(h)$ only the heights of the new points matter. Measure
heights in current units and time linearly, such that the total remaining time is one. Then points arrive at unit rate. If
$\omega(s)$ is the value with remaining time $s$, a point $z$ is worth selecting if and only if $h(z)<\omega(s)$,
which gives \eqref{ode}. A rule $r$ that ignores $h$ has expected rank $A_r$ among the new
points, and an old point $z$ ends up below its selection with probability $B_r(z)$.
\end{proof}

The solution of \eqref{ode} is explicit. Let $z_1<z_2<\dots$ be the elements of $h$ and
$\Sigma_l=z_1+\dots+z_{l-1}$. On $l-1\le\omega\le l$ the speed of descent is $(\omega-l+1)z_l+\Sigma_l$, so the passage from $l$ to
$l-1$ takes the time
\begin{equation}\label{jump}
   z_l^{-1}\log(1+z_l/\Sigma_l).
\end{equation}
If $h$ is infinite, $F(h)<\infty$ implies $\sum_lz_l^{-2}<\infty$. Hence $\Sigma_l\ge c\,l^{3/2}$ for some $c>0$ and all large $l$, and the times \eqref{jump} have a finite sum. The estimate $w(h)\ge\omega(1)$ then follows
from the finite case, applied to the $n$ lowest points of $h$, for $n\to\infty$.

For an open-loop rule with a piecewise constant threshold in linear time, $A_r$ and $B_r$ are finite sums, and $B_r$ is convex and decreasing.

\subsection{A comparison identity}
\begin{proposition}\label{prop:id}
Let $\beta$ be a rule that up to a time $T$ selects a point $(t,x)$ if and only if $x<b_t$, where
$b_t\le M_0$ is determined by the past, and that uses the reference rule after $T$. Let $C$ be its expected
rank, $\sigma$ the time of its selection and $h_t$ the history at time $t\le\sigma$. Put
\[
 \mathfrak a_t=\int_0^{b_t}\bigl[1+x+h_t(x)-W(h_t+\delta_x)\bigr]_+\dd x,\qquad
 \mathfrak r_t=\int_{b_t}^\infty\bigl[W(h_t+\delta_x)-1-x-h_t(x)\bigr]_+\dd x ,
\]
where $h+\delta_x$ denotes $h$ with the additional point $x$. Then, with the notation $\E[X;A]=\E[X\ind_A]$,
\begin{equation}\label{id}
  V=C-\E\int_0^{T\wedge\sigma}(\mathfrak a_t+\mathfrak r_t)\dd t-\E\bigl[F(h_T)-W(h_T);\,\sigma>T\bigr].
\end{equation}
\end{proposition}
The term $\mathfrak a_t$ accounts for points that $\beta$ selects but should reject, and $\mathfrak r_t$ for points that it rejects but
should select.
\begin{proof}
For $M\ge\max(M_0,2)$ let $W_M(t,h)$ be the minimal expected rank from time $t\le T$ on if no point of height above
$M$ may be selected before $T$. Only finitely many points of height at most $M$ arrive before $T$. By backward
induction over these points, the minimal cost at the arrival of such a point is
$\min\{1+x+h(x),W_M(t,h+\delta_x)\}$. Let $D_i$ be the expected cost if $\beta$ decides at the first
$i$ of these points and the minimal cost $W_M$ is charged after them. Then $D_0=W_M(0,\varnothing)$, and $D_i$ tends to
$D_\infty=C-\E[F(h_T)-W(h_T);\sigma>T]$. A decision of $\beta$ at a point costs nothing extra if it attains the minimum and otherwise
$|1+x+h(x)-W_M(t,h+\delta_x)|$. The points arrive with intensity $\dd t\dd x$, independently of the
past. Summation over $i$ gives $D_\infty-D_0=\E\int_0^{T\wedge\sigma}(\mathfrak a_t+\mathfrak r_t)\dd t$, with $W_M$ in place of $W$ and $M$ in place of the upper limit in $\mathfrak r_t$.

Let $M\to\infty$. If the selections of a rule above $M$ before $T$ are replaced by a transition to the reference rule, its cost increases by at most
$\E\int_t^T\!\int_M^\infty(F(h_u)-x)_+\dd x\dd u$. This tends to zero, because $F(h_u)$ has a finite second moment. Hence $W_M(t,h)$ decreases to $W(h)$. Since $W_M\le F$ and $F(h+\delta_x)\le F(h)+1$, the first integrand is at most
$1+M_0+h_t(M_0)$ and the second one is at most $(F(h_t)-x)_+$. These bounds are integrable, so dominated
convergence gives \eqref{id}.
\end{proof}

\section{The lower bound}\label{sec:low}
Our base rule $\beta$ has two deterministic thresholds $d_t\le a_t$. Until the time $T$ it selects a point of height $x$ if $x<d_t$, or if $x<a_t$ and no earlier point lies below it. Its threshold in the sense of
Proposition~\ref{prop:id} is therefore $b_t=\max\{d_t,\min(a_t,m_t)\}$, where $m_t$ is the height of the lowest rejected point. The law of the history on the event $\sigma>t$ is known explicitly
(Appendix~\ref{app:law}): $m_t$ has an elementary density, and given $m_t$ the other rejected points form a Poisson process. Let $C_0=\E[1+X+h_\sigma(X);\,\sigma\le T]$, where $X$ is the height of the selected point, and let $p_T=P(\sigma>T)$. For a real number $q$ put
\begin{align*}
 \calA(q)&=\int_0^T\E\Bigl[\int_0^{b_t}\bigl[1+x+h_t(x)-q-w(h_t+\delta_x)\bigr]_+\dd x;\,\sigma>t\Bigr]\dd t,\\
 \calR&=\int_0^T\E\Bigl[\int_{b_t}^\infty\bigl[U^{r}(h_t+\delta_x)-1-x-h_t(x)\bigr]_+\dd x;\,\sigma>t\Bigr]\dd t,\\
 \Phi(q)&=C_0+p_T\,q+\E\bigl[w(h_T);\,\sigma>T\bigr]-\calA(q)-\calR .
\end{align*}
The rule $r$ in $\calR$ ignores the history, but it may be chosen according to $t$, $x$ and $m_t$.

\begin{lemma}\label{lem:self}
If $\Phi(q)>q$, then $V\ge\Phi(q)>q$.
\end{lemma}
\begin{proof}
On the event $\sigma>T$ the expected rank in Proposition~\ref{prop:id} is $F(h_T)$. This term cancels, and inserting Lemma~\ref{lem:LU} into \eqref{id} gives $V\ge\Phi(V)$. The points below $b_t$ are selected at the rate $b_t$, so the slope of $\calA$ as a function of
$q$ is not below $-\E\int_0^{T\wedge\sigma}b_t\dd t=p_T-1$. Hence $\Phi(q)-q$ is nonincreasing. It is at most zero at $q=V$ and positive at the given $q$, so that $q<V$. Now
Lemma~\ref{lem:LU}(a) holds with $q$ in place of $V$, and the same insertion gives $V\ge\Phi(q)$.
\end{proof}

The lemma needs no other lower bound for $V$. We use $T=5.5$, thresholds $d_t$ from $1.40$ to $2.05$ and $a_t$ from $1.56$ to $2.22$, and the value $q=2.303$. Appendix~\ref{app:low} specifies the rule and
reduces $\calA(q)$, $\calR$ and the end term $\E[w(h_T);\sigma>T]$ to finite sums. The error terms are given in Section~S1 of the supplement. The result is
\begin{center}
\begin{tabular}{lr}
\toprule
$C_0\ \ge$ & 2.31664143\\
$p_T\,q+\E[w(h_T);\sigma>T]\ \ge$ & 0.00743769\\
$\calA(q)\ \le$ & 0.00900241\\
$\calR\ \le$ & 0.01189255\\
\midrule
$V\ \ge\ \Phi(q)\ \ge$ & 2.303184\\
\bottomrule
\end{tabular}
\end{center}
This proves the lower bound in Theorem~\ref{thm:main}.

\section{The upper bound}\label{sec:up}
The upper bound is the expected rank of an explicit rule with finite memory. The heights are divided into cells by numbers
$e_0<e_1<\dots$, and the cells sink together with the points. Time is divided into stages. In stage $j$ the rule
selects every point below $e_j$. It remembers how many rejected points lie in each of the fine cells between $e_j$ and about
$2.4$ in current height, and in one or two coarse cells above them. Of the rejected points below $e_j$ it remembers only the approximate sum of the heights. At the beginning of each short time slot it chooses one of
two kinds of action from a table, according to these numbers:
\begin{enumerate}\itemsep1pt
\item[(a)] select every point below $e_i+\theta(e_{i+1}-e_i)$, where $\theta$ is a multiple of $1/4$;
\item[(b)] select every point below $e_i$, and select the first point that arrives in cell $i$ during the slot if at most $\rho$ of the
recorded points of that cell lie below it.
\end{enumerate}
The recorded position of a point may be lower than its true position, but never higher. This keeps the recorded points of
a cell independent and uniformly distributed, and the expected rank computed from the recorded positions is an upper estimate of
the true one.

\begin{lemma}\label{lem:dp}
The backward recursion of Appendix~\ref{app:up} computes a number that is at least the expected rank of an
admissible rule.
\end{lemma}

Every such number is an upper bound for $V$. Our configuration has 24 stages, time slots of length at most $0.006$
and up to 57 million states. The recursion gives $V\le2.308260$, which completes the proof of
Theorem~\ref{thm:main}.

\section{Statistical bounds and a numerical value}\label{sec:num}
Simulation determines $V$ much more precisely, but only with a confidence statement. For this we need an explicit rule that is almost
optimal, and an upper bound for its loss.

\subsection{An almost optimal rule}\label{sec:pi}
Let
\[
  D(x)=1+x+h(x)-F(h+\delta_x)=x-\tfrac43-S(x)+h(x)-\sum_{z\in h}S(z)
\]
be the excess cost of selecting $x$ over rejecting it and continuing with the reference rule. This function increases with $x$. The rule
$\pi$ sees only the rejected points below the height $L=96$. It uses the conditional mean of $D(x)$ given these points,
\[
  \widehat D(x)=x-\tfrac43-S(x)+h(x)-\sum_{z\in h,\;z\le L}S(z)-\frac{4(\e^t-1)}{3L} .
\]
Until the time $T=15\log2$ it selects a point of height $x\le\frac92$ if and only if $x$ lies below the zero $b_t$ of $\widehat D+\alpha$. Here
$\alpha\in[0,\frac12]$ is a fixed function of $t$ and of the visible points, which was fitted in advance and anticipates the gain from later decisions.
A similar rule with a constant offset is studied in \cite{GC}. In rare exceptional states $b_t$ is replaced by $2$. After the time $T$ the rule $\pi$
follows the reference rule. Section~S2.1 of the supplement contains the details.

The expected rank of the reference rule is $\frac73$. Comparison with this rule gives
\begin{equation}\label{gain}
  C_\pi=\tfrac73-\E\int_0^{T\wedge\sigma}\!\int_{b_t}^2\widehat D(x)\dd x\dd t
\end{equation}
for the expected rank $C_\pi$ of $\pi$. The integrals are observable, so $C_\pi$ can be estimated without bias.

\subsection{Bounds for its loss}
Proposition~\ref{prop:id} expresses the loss $C_\pi-V$ by the unknown cost $W$ along the paths of $\pi$. We now follow the
paths of an optimal rule $\pi^*$ instead. Then only the cost of $\pi$ is needed. Let $C_\pi(t,h)$ be the expected rank of $\pi$ if it starts at time $t$ with the
history $h$, and let
\[
  m(x)=1+x+h(x)-C_\pi(t,h+\delta_x) .
\]
The loss is the expected sum of the numbers $\pm m(x)$ over all points at which $\pi^*$ is still active and decides differently from $\pi$, with the
positive sign if $\pi$ selects the point. The rule $\pi^*$ is unknown, but it selects no point with $D(x)>0$, because the reference rule is available
after a rejection. Theorem~\ref{thm:main} gives $V>2.3017$. By Lemma~\ref{lem:LU}(a) the rule $\pi^*$ therefore selects every point with
\begin{equation}\label{must}
   1+x+h(x)<2.3017+w(h+\delta_x) .
\end{equation}
Hence it can be active at time $t$ only if no earlier point satisfied \eqref{must}. We replace its activity by this observable event and $\pm m(x)$ by
the positive part. The positive part of a conditional mean is at most the expected positive part of an average over independent
continuations of $\pi$, which can be simulated. The details in Section~S2 of the supplement lead to the following result.

\begin{theorem}\label{thm:stat}
The random variables $G\in[-0.89,2.81]$ and $Y\in[0,39.3]$ defined in Section~S2 of the supplement can be simulated, and
\[
  \tfrac73-\E G-\Gamma\,\E Y-3\cdot10^{-9}\ \le\ V\ \le\ \tfrac73-\E G+10^{-10},\qquad \Gamma=1.3348457 .
\]
\end{theorem}
Here $\E G$ is the expectation in \eqref{gain}, up to rounding, and $\Gamma\,\E Y$ is an upper bound for the loss. Since $G$ and $Y$ are bounded, exponential inequalities give
confidence intervals without a limit theorem. From $3.6\cdot10^9$ independent copies of $G$ and $10^9$ of $Y$ we obtain
\begin{center}
\begin{tabular}{ccc}
\toprule
coverage & lower bound for $V$ & upper bound for $V$\\
\midrule
$95\%$ & 2.30650844 & 2.30651003\\
$99.9\%$ & 2.30650823 & 2.30651024\\
\bottomrule
\end{tabular}
\end{center}
The coverage is proved in Section~S2.5 of the supplement for ideal random numbers and exact arithmetic.

\subsection{A numerical value}\label{sec:value}
The upper bound for the loss in Theorem~\ref{thm:stat} is not sharp. Its numerical value is $6.5\cdot10^{-7}$. The loss itself follows from
Proposition~\ref{prop:id} if the unknown optimal cost $W$ is replaced by the cost of continuing with $\pi$. This matters only
at wrong decisions of $\pi$, and there it changes the integrand by the loss still to come. The resulting error is of second order. We
estimate it to be below $10^{-9}$. With a more efficient estimator for $C_\pi$, described in Section~S3 of the supplement, the results are
\begin{center}
\begin{tabular}{lr@{\,}l}
\toprule
expected rank $C_\pi$ of the rule $\pi$ & 2.306509507 & (37)\\
loss $C_\pi-V$ & 0.000000357 & (5)\\
\midrule
$V$ & 2.306509150 & (38)\\
\bottomrule
\end{tabular}
\end{center}
with standard errors of the last digits in parentheses. This is \eqref{value}, and the central limit theorem gives the $95\%$ interval in
the last line of Table~\ref{tab:hist}.

\section{Concluding remarks}
\emph{Precision.} With our base rule, our comparison rules and the estimates of Lemma~\ref{lem:LU}, exact integration would raise the lower
bound only to about $2.3039$, as a simulation shows. The main loss is due to Lemma~\ref{lem:LU}(a). For typical histories its right-hand side is too small by roughly $0.08$. The upper bound decreases slowly with the memory. With 28 million instead of 57
million states the recursion gives $2.30847$. Certified bounds with a precision of $10^{-6}$ seem to require a new idea.

\emph{The value of the past.} The best memoryless rules attain $2.32659$. By \eqref{value} the use of the past
lowers the expected rank by a further $0.0201$.

\emph{Closed form.} We do not know a closed form for $V$, and none should be expected \cite{GC1}. The cost after
one rejected point involves the cost after two, and so on without end.

\paragraph{Data and code.} The programs, the results for the single time slots, the simulation data and all logs are available as ancillary files of this arXiv submission, together with the supplement.

\paragraph{Use of AI.} The arguments and programs were developed with extensive use of Claude (Anthropic). The authors take full responsibility for the content.

\appendix
\section{Estimates for the lower bound}\label{app:low}
\subsection{The base rule and its histories}\label{app:law}
In this section time is measured by the remaining linear time $s=\e^{-t}$, and a point that has the height $x$ at time $t$ is described by its \emph{frozen height} $y=x/s$. In these coordinates the points form a Poisson process of
unit intensity and do not move, and the selection of $y$ at time $s$ costs $1+sy+h(y)$.

The interval $(0,T)$ is divided into $230$ slots, of length $0.0125$ up to $t=1.5$, $0.025$ up to $t=3$ and $0.05$ up to $T=5.5$. Let $1=s_0>s_1>\dots$ be their end points in linear time. In slot $k$ the thresholds have constant frozen heights
$d_k\le a_k$, and both sequences are nondecreasing. At the midpoint of a slot the current heights of the thresholds are $\bar d(t)$ and $\bar a(t)$. These functions are piecewise linear with the following values, and constant after $t=2.2$:
\begin{center}
\begin{tabular}{l@{\quad}*{8}{r}}
\toprule
$t$ & 0 & 0.15 & 0.3 & 0.5 & 0.75 & 1.05 & 1.5 & 2.2\\
\midrule
$\bar d(t)$ & 1.40 & 1.40 & 1.45 & 1.65 & 1.82 & 2.01 & 2.05 & 2.05\\
$\bar a(t)$ & 1.56 & 1.66 & 1.81 & 2.01 & 2.14 & 2.22 & 2.22 & 2.20\\
\bottomrule
\end{tabular}
\end{center}

Suppose that $\beta$ is active at time $s$ in slot $k$, and let $m$ be the lowest rejected point.
\begin{itemize}\itemsep2pt
\item \emph{Case I: $m\ge a_k$.} Then no point below $a_k$ has arrived. This has the probability $\e^{-(1-s)a_k}$, and the rejected points form a Poisson process with intensity $1-s$ on $(a_k,\infty)$. The rule $\beta$ selects at the rate $a_k$.
\item \emph{Case II: $m<a_k$.} The point $m$ was rejected although no earlier point was lower. So it arrived in a slot $i$ with $a_i\le m$. A point $y>m$ was rejected if and only if $d_i\le y$ in the slot $i$ of its arrival. If it arrived before $m$, this is satisfied automatically,
because then $d_i\le a_i\le m<y$. Let $s_a(y)$ and $s_d(y)$ be the first $s_i$ with $a_i>y$ and with $d_i>y$, respectively, and zero if there is none. Then $m$ has the density
\[
  f(m)=(1-s_a(m))\exp\Bigl(-\int_s^1\max\{d(u),m\}\dd u\Bigr),\qquad a_0\le m<a_k,
\]
where $d(u)$ is the frozen threshold at time $u$. Given $m$, the other rejected points form a Poisson process on $(m,\infty)$ with intensity $1-\max\{s,s_d(y)\}$ at $y$. The rule $\beta$ selects at the rate $\max\{d_k,m\}$.
\end{itemize}
The constants $C_0$ and $p_T$ are therefore integrals of elementary functions over $s$ and $m$. They are enclosed with Taylor expansions in small cells.

\subsection{The acceptance part \texorpdfstring{$\calA(q)$}{A(q)}}\label{app:acc}
Each slot is divided into sub-slots. On a sub-slot that starts at $s'$ measure all heights in the units of $s'$. Then a candidate is a number $x$ below the threshold, and at time $s=\kappa s'$ its current height is $\kappa x$. Points that are rejected during the sub-slot are left out. They lie above all candidates and raise $w$, so
this increases the integrand. Given the history at time $s'$, the rule is still active at time $s$ with a probability of at most $\e^{-(1-\kappa)b}$, where $b$ is a lower bound for its threshold. Let $N$ and $\Sigma$ be the number and the sum of the rejected heights below $x$. Both are zero if $x<m$, in particular in Case~I.

The candidate belongs to the history $h+\delta_x$. By \eqref{jump}, $\omega$ comes down from
infinity to $N+1$ in the time $\Theta=\Theta(\Sigma+x)$, where
\[
  \Theta(\varsigma)=\sum_{z_l>x}z_l^{-1}\log(1+z_l/\Sigma_l),\qquad \Sigma_l=\varsigma+\sum_{x<z_i<z_l}z_i .
\]
Put $\mu=1+\kappa x-q$, $\Psi=\mu x+\Sigma$, $c=\kappa-\Theta-x^{-1}\log\frac{x+\Sigma}{\Psi}$ and $c_2=x^{-1}\log\frac{\Psi}{\Sigma}$. We have $\mu <1$, because
all thresholds are smaller than $q$. If $\mu \ge0$, the integrand $e$ satisfies
\begin{equation}\label{exc}
\begin{aligned}
 e&=0 &&(c\le0),\\
 e&=\bigl(\mu+\tfrac\Sigma x\bigr)\bigl(1-\e^{-xc}\bigr) &&(0\le c\le c_2),\\
 e&\le \mu+N\bigl(1-\e^{-\frac\Sigma N(c-c_2)}\bigr) &&(c\ge c_2).
\end{aligned}
\end{equation}
For $\Sigma=0$ we put $c_2=\infty$. Here $c$ is the time that remains after $\omega$ has reached the level $N+\mu$, where selecting and rejecting cost the same, and $c_2$ is the time from this
level down to $N$. The last bound says that the descent from the level $N$ is fastest if all $N$ points have the same height. To descend by $d$, points
of total height $\varsigma\ge d\Sigma/N$ have to be passed, since the highest come first. This takes the time
$\int_{\Sigma-\varsigma}^\Sigma \dd u/(u\,z(u))$, where $z(u)$ is the height being passed and $\int_{\Sigma-\varsigma}^\Sigma \dd u/z(u)=d$. Since $z(u)$ is
nondecreasing, Chebyshev's integral inequality bounds the time from below by $\frac d\varsigma\log\frac \Sigma {\Sigma-\varsigma}\ge\frac N\Sigma\log\frac N{N-d}$.

For fixed $\Sigma$ and $c$ the bound in \eqref{exc} is concave in $N$. By Jensen's inequality $N$ may be replaced by its conditional mean
given $\Sigma$. Given $m$, the rejected points below and above $x$ are independent. So it suffices to compute the law of $\Sigma$ together with $\E[N;\Sigma]$, and the law of $\Theta(\Sigma)$ for fixed values of $\Sigma$.

\paragraph{Summation.} The first law is computed by adding the points below $x$ from the bottom up, and the second one, for $\Sigma$ on a grid, by adding the points above $x$ from the top down. Both sums proceed by small height cells. With few exceptions the contribution of a cell is replaced by its two extreme values, with probabilities that preserve the mean. As a
function of $\Sigma$, of $\Theta$ or of $x$, the right-hand side of \eqref{exc} has only convex corners, and between them its second derivative is bounded below by an elementary expression. This bounds the error of each replacement, of the interpolation on the grid and of the trapezoid rule in $x$. Candidates with $\mu<0$ are compared
with the first point of the lattice in $x$ for which $\mu\ge0$. The error terms are derived in Section~S1 of the supplement. Together they make up one percent of the bound for $\calA(q)$, and the candidates with $\mu<0$ contribute half a percent.

\paragraph{Rounding.} All weights and tables are upper bounds, and every operation with them is rounded upward. The other quantities are enclosed in intervals with outward rounding. The exponential function and the logarithm
are computed from Taylor polynomials with a bound for the remainder.

\subsection{The rejection part \texorpdfstring{$\calR$}{R}}\label{app:rej}
Measure heights in the units of the start of the slot, and let $\kappa$ be the remaining linear time as before. For a candidate $x$ above the threshold the integrand is
\[
  \E\Bigl[A_r+B_r(\kappa x)-1-\kappa x+\sum_{z>x}B_r(\kappa z)-\sum_{z<x}\bigl(1-B_r(\kappa z)\bigr)\Bigr]_+ ,
\]
where $z$ runs through the rejected points. Those of the present slot have intensity $1-\kappa$ above the threshold. The integrand is convex in $\kappa$ for a fixed
history, because $B_r$ is convex. It is also convex in the intensity of the new points below $x$, and in that of the new points above $x$. Indeed the
points on one side of $x$ all move the argument in the same direction, and the second difference of a convex function for two steps of the same sign is
nonnegative. In linear time all three parameters are affine functions. The integrand is therefore at most the multilinear interpolation between the eight
corners of the parameter region.

At a corner we need the expectation of a convex nondecreasing function of a compound Poisson sum. In each height cell $B_r(\kappa z)$ is replaced by its two
extreme values, with a mean not below the true one, and values are put on a lattice by linear interpolation. Both steps can only increase the expectation. The integration over $x$ and over the time is described in Section~S1.5 of the supplement.

For each slot, each small range of candidates and several classes of $m$ we take for $r$ the best of $85$ open-loop rules, whose thresholds approach $1.99$ exponentially from starting values between $1$ and $5$, and of $83$ rules with finite memory. The latter are rules as in Section~\ref{sec:up}, with slightly different constants, applied to
the new points only. The recursion of Appendix~\ref{app:up} yields an upper bound for $A_r$, and a forward pass through its tables yields a convex upper bound for $B_r$.

\subsection{The end term \texorpdfstring{$\E[w(h_T);\sigma>T]$}{E w(h)}}\label{app:end}
The functional $w$ is an infimum of linear functionals of $h$, hence superadditive. In Case~II the points of $h_T$ above $m$ form, given $m$, the sum of $12$ independent Poisson processes with $1/12$ of the intensity. If $h'$ is one of them and $\bar m$ the current height of $m$, then
\[
  \E[w(h_T);\sigma>T]\ge\E\bigl[12\,w(h')+\e^{-\bar m};\text{ Case II}\bigr].
\]
The mean of $w(h')$ is estimated from below by the method of Section~\ref{app:acc}, see Section~S1.6 of the supplement.

\section{The recursion for the upper bound}\label{app:up}
\emph{Proof of Lemma~\ref{lem:dp}.} A state consists of the time, of the counts in the fine and coarse cells, and of a number $\vartheta$ that stands for the sum of the frozen heights of the low points, see below. We claim that, given the state, the recorded positions
of the points in each cell are independent and uniform.
\begin{itemize}\itemsep2pt
\item All points in a coarse cell have been rejected without looking at their position. They are uniform, and are split binomially when the cell is divided
at a change of stage. Points above the coarse cells are not looked at and remain Poisson.
\item After action (a) with $\theta>0$ the rejected points of cell $i$ have relative position $u>\theta$. The rule records $(u-\theta)/(1-\theta)$ instead. This is
uniform on $(0,1)$ and not larger than $u$.
\item In action (b) the rank of the new point among the recorded ones is independent of the unordered set of all of them. Given rejection, this set is therefore again a set of
independent uniform points. Further points of the cell in the same slot are rejected.
\end{itemize}
A point that is rejected in a slot never lies below a point that is selected later in the same slot, so only the points recorded at the beginning of the slot count. The expected cost in a slot is thus an elementary integral of exponentials. It is computed with the recorded positions. These are never above the true ones, so the computed
number of earlier points below the selected one is never too small.

\emph{Low points.} After stage $j$ the threshold always lies above $e_{j+1}$. Consider a rejected point of frozen height $z$ in cell $j$. While the rule is active, new points
arrive below it at the rate $z$ in linear time, and all of them are selected. The old point therefore ends up below the selected one with probability $1-z\,\E\tau$, where $\tau$ is the linear
time until selection. For given decisions the expected rank is thus an affine function of the sum $\vartheta$ of the heights of all low points, with slope $-\E\tau$. The tables contain it for a few values of $\vartheta$. When a cell is dropped, the rule passes from $\vartheta$ to one of the two neighbouring
tabulated values $\vartheta'$, and $(\vartheta'-\vartheta)\E\tau$ is added to the cost. Two further tables contain lower and upper bounds for $\E\tau$. If the position of a low point is unknown, its mean is used.

\emph{Caps.} If the total count of the fine cells or the count of a coarse cell would exceed its cap, or if more than a few points arrive in one cell during a slot, points are forgotten. They are chosen at random among the points of the cell, including the new ones and independently of the positions, so the remaining points are again independent and uniform.
The rule selects all points of current height up to $0.9261$ and none above $3.2$. It is still active with probability at least
$c^{3.2}$ when the remaining linear time has been multiplied by $c<1$. A forgotten point of current height $z$ therefore ends up below the selected one with
probability at most $1-\int_0^1c^{3.2}\min(z,0.9261/c)\dd c$. This amount is charged, with $z$ the lower end of the cell at the end of the slot.

\emph{End.} At $t=2.48$ the rule switches to one of $65$ open-loop rules, which is chosen according to the counts and ends with the reference rule. Its cost is a finite sum.

\emph{Rounding.} All operations are rounded upward. Factors that multiply the negative numbers $-\E\tau$ are replaced by lower bounds, all other factors by upper bounds.

In every state and slot the action with the smallest computed cost is taken. By induction the number obtained for the empty state is at least the expected rank
of an admissible rule. \hfill$\square$

\end{document}